\documentclass[12pt]{article}
\usepackage{amsmath,amssymb,amsthm}
\usepackage[margin=1in]{geometry}
\usepackage[hidelinks]{hyperref}
\usepackage{version}
\usepackage{color}
\usepackage{datetime}
\usepackage[normalem]{ulem}
\usepackage{graphicx}
\usepackage{tikz}
\usetikzlibrary{calc,intersections}

\usepackage{float}

\definecolor{dark_purple}{rgb}{0.4, 0.0, 0.4}
\definecolor{dark_green}{rgb}{0.0, 0.7, 0.0}

\newcommand\hol{{\mathcal O}}
\renewcommand\O{\Omega}
\newcommand\Op{{\rm Op}}

\usepackage{latexsym}
\usepackage{amssymb}
\usepackage{euscript}

\def\mcc{M\raise.5ex\hbox{c}C}
\def\mccarthy{M\raise.5ex\hbox{c}Carthy}

\def\K{{\cal K}}
\def\M{{\cal M}}

\def\HH{{\cal H}} 
\def\LL{{\cal L}}

\def\l{\lambda}

\let\i=\infty

\def\la{\langle}
\def\ra{\rangle}
\def\={\ = \ }

\def\A{{\cal A}}

\def\C{\mathbb C}
\def\R{\mathbb R}
\def\T{\mathbb T}
\def\D{\mathbb D}

\def\be{\setcounter{equation}{\value{theorem}} \begin{equation}}
\def\ee{\end{equation} \addtocounter{theorem}{1}}
\def\beq{\begin{eqnarray*}}
\def\eeq{\end{eqnarray*}}

\def\bl{\begin{lemma}}
\def\el{\end{lemma}}
\def\bt{\begin{theorem}}
\def\et{\end{theorem}}
\def\bprop{\begin{prop}}
\def\eprop{\end{prop}}
\def\bd{\begin{definition}}
\def\ed{\end{definition}}
\def\br{\begin{remark}}
\def\er{\end{remark}}
\def\bexer{\begin{exercise}}
\def\eexer{\end{exercise}}
\def\bfig{\begin{figure}}
\def\efig{\end{figure}}

\newtheorem{theorem}{Theorem}[section]
\newtheorem{prop}[theorem]{Proposition}
\newtheorem{lemma}[theorem]{Lemma}
\newtheorem{cor}[theorem]{Corollary}

\newtheorem{remark}[theorem]{Remark}
\newtheorem{defin}[theorem]{Definition}

\def\be{\begin{equation}}
\def\ee{\end{equation}}

\newcommand{\G}{\mathbb G}
\newcommand{\Log}{\operatorname{Log}}
\newcommand{\id}{\mathrm{id}}
\DeclareMathOperator{\spec}{\sigma}
\newtheorem{corollary}[theorem]{Corollary}
\newtheorem{proposition}[theorem]{Proposition}
\newcommand\car{Carath\'eodory\ }
\renewcommand\M{{\mathbb M}}
\renewcommand\H{{\mathcal H}}
\renewcommand\LL{{\mathcal L}}

\title{Extension sets and Ando sets in the tridisk}
\author{\L{}ukasz Kosi\'nski
\thanks{Partially supported by Opus grant no. 2025/59/B/ST1/02379 of the National ScienceCenter.
 ORCID 0000-0002-9115-8545.}\\
 Jagiellonian University\\ Krakow\\
 \texttt{lukasz.kosinski@uj.edu.pl}
 \and
 John E. McCarthy
 \thanks{Partially supported by National Science Foundation Grant DMS 2554487.
 ORCID 0000-0003-0036-7606. MSC classification: 32F45.}\\
 Washington University in St. Louis\\
 \texttt{mccarthy@wustl.edu}}
\date{\today}

\begin{document}
\bibliographystyle{plain}
\maketitle

\begin{abstract}
Let $\K$ be the surface in the tridisk defined by
$x+y+z=xy+yz+zx$.   We prove
 that $\K$ has the complete norm-preserving extension property:
every bounded matrix-valued holomorphic function on $\K$ extends to the
tridisk without increasing its supremum norm.  We also prove an
analogue of the complete Ando inequality: if a commuting triple of strict
contractions $T$ satisfies the equation defining $\K$, then 
 for every matrix-valued polynomial $Q$ we have $\| Q(T)\| \le \| Q \|_\K$.
\end{abstract}

\section{Introduction}
\label{seca}

Let $\D$ denote the open unit disk, and consider the two-dimensional algebraic surface in $\D^3$
\begin{equation}\label{eqa1}
\notag
 \K=\{(x,y,z)\in\D^3:x+y+z=xy+yz+zx\}.
\end{equation}
The purpose of this note is to show that  $\K$ is both a complete extension set with respect to the tridisk and an Ando set.

Let $V$ be a subset of a domain $\Omega$ in $\C^d$. We shall say that $V$ is an {\em extension set} (with respect to $\Omega$)  if every bounded holomorphic function on $V$ has an isometric extension to a bounded holomorphic function on $\Omega$. If this is also true for every bounded holomorphic matrix-valued function, we say $V$ is a {\em complete extension set}. Our first theorem is that $\K$ is a complete extension set with respect to $\D^3$.

\begin{theorem}\label{thma1}
For every $r \ge 1$ and every $\phi \in H^\infty(\K, \M_r)$ there is a $\Phi\in H^\infty(\D^3, \M_r)$
such that $\Phi|_\K=\phi$ and $\|\Phi\|_{\D^3}=\|\phi\|_\K$.
\end{theorem}

Indeed, we will show that $\Phi$ can  actually be chosen in the Schur-Agler class if $\| \phi \|_\K \le 1$ (see Subsection \ref{subsecbc1}).
  In \cite[Theorem~1.2]{kmc26}
we proved that every algebraic Carath\'eodory set in the tridisk  either is a retract or, after an automorphism
of the tridisk, is $\K$. (See Subsection \ref{subsecba} for the definition of a \car set.) So we get the
following rigidity result.

\begin{corollary}\label{cora1}
 Every algebraic Carath\'eodory set in the tridisk has the complete extension property.
\end{corollary}

Let $V$ be a semi-algebraic set in $\C^d$, which means $V$ is given by polynomial equations and inequalities. Let
$\Op(V)$ denote all $d$-tuples of commuting operators on a Hilbert space that satisfy the same equalities and inequalities, where we replace absolute values by operator norms.
Loosely speaking, we
say $V$ is an Ando set if, for every polynomial $p \in \C[x_1, \dots, x_d]$, we have
\be
\label{eqa1.21}
\| p(T) \| \le \sup_{x \in V} |p(x)|\quad \forall\ T \in \Op(V).
\ee
If the same inequality holds whenever $p$ is a matrix-valued polynomial, we say $V$ is a complete Ando set. (For a precise definition, see Subsection \ref{subsecbc2}.)

In this terminology, Ando's theorem \cite{and63} says $\overline{\D^2}$ is a complete Ando set,
and von Neumann's inequality \cite{vonN51} says $\overline \D$ is an Ando set. 
  In \cite{kmc27}
we asked if $\K$ is an Ando set; the answer is yes, and indeed it is a complete Ando set.
Specifically, the following holds.

\begin{theorem}\label{thma2}
Let $T_1,T_2,T_3$ be commuting strict contractions on a Hilbert
space $\HH$ and suppose that
\begin{equation}\label{eqa2}
 T_1+T_2+T_3=T_1T_2+T_1T_3+T_2T_3.
\end{equation}
Then for every matrix-valued polynomial $p$ in three variables,
$\|p(T_1,T_2,T_3)\|\leq\|p\|_\K$.
\end{theorem}

The word ``strict'' in Theorem~\ref{thma2} is necessary, even for scalars. Indeed, consider the polynomial 
$p(x,y,z) = x+y+z$. We have $\| p\|_\K = 2$ { (see Remark \ref{remf1})}, but $p(1,1,1) = 3$.
Although the point $(1,1,1)$ is in the variety $ \{(x,y,z)\in\C^3:x+y+z=xy+yz+zx\}$, it is not
in the closure of $\K$.

We first prove Theorem \ref{thma2} for symmetric polynomials,
by passing to the symmetrized tridisk and developing variants
of results of B. Bisai and S. Pal \cite{bp21a} and of
Pal \cite{pal23}. We strengthen this to an inequality for
bounded holomorphic functions of finite-dimensional tuples,
and use a finite interpolation argument to prove
Theorem \ref{thma1} for symmetric functions.

To remove the symmetry hypothesis, we make a change of
variables so that $\K$ is given by a linear equation.
This produces a two-dimensional group of automorphisms
of $\K$ by translations. We use these automorphisms to
translate, symmetrize, and translate back. Because of 
Gaussian damping, the five extra terms from the
symmetrization tend to zero. This yields the general
case of Theorem \ref{thma1}, and the same argument in
the holomorphic functional calculus yields the general
case of Theorem \ref{thma2}.

The paper is organized as follows.  In Section~\ref{secb} we recall the
notions of extension set, Carath\'eodory set and spectral set, and fix the
notation that will be used throughout.  In Section~\ref{secc} we describe
the relevant slice of the symmetrized tridisk.  Section~\ref{secd} proves
the estimates needed in the symmetric case and proves Theorems \ref{thma1} 
and \ref{thma2} in the symmetric case (Theorems \ref{thmdc1} and \ref{thmda1} respectively).
  Section~\ref{sece} uses the strip
coordinates and the translation argument to prove Theorem~\ref{thma1}.
Section~\ref{secf} applies the same idea to prove Theorem~\ref{thma2}.

\section{Background and definitions}
\label{secb}

The proofs use ideas from both several complex variables and operator theory.
We collect here the facts that will be used later. 

\subsection{Holomorphic functions and extension sets}
\label{subsecba}

Let $X$ be a subset of $\C^d$, not necessarily open.  A function $\phi$
defined on $X$ is called holomorphic if for every $\lambda\in X$ there is a
neighborhood $U$ of $\lambda$ in $\C^d$ and a holomorphic function $\Phi$ on
$U$ such that $\Phi=\phi$ on $U\cap X$.  We write $\hol(X)$ for the set of
such functions and
\[
 H^\infty(X)=\{f\in\hol(X):\|f\|_X<\infty\},\qquad
 \|f\|_X=\sup_{x\in X}|f(x)|.
\]
For an $r\times r$ matrix-valued holomorphic function $f$ we use
\[
 \|f\|_{H^\infty(X,\M_r)}=\sup_{x\in X}\|f(x)\|_{\M_r}.
\]

Let $V$ be an analytic subvariety of a domain $\Omega\subseteq\C^d$.
We shall say that $V$ is \emph{algebraic} if $V={\mathfrak V}\cap\Omega$
for some algebraic set ${\mathfrak V}\subseteq\C^d$.
We shall say that $V$ has the {\em
$N$ point extension property} with respect to $\O$ if, whenever there are $N$ points $\l_1, \dots, \l_N$ in $V$ and
a holomorphic function $\phi : V \to \D$, then there is a holomorphic function $\Phi : \O \to \D$ 
such that $\Phi(\l_j) = \phi(\l_j)$ for every $1 \le j \le N$.
We say that $V$ is a {\em Carath\'eodory set} if it has the 2 point extension property (see Subsection \ref{subsecbb}).
We shall say $V$ has the {\em extension property} if every holomorphic function in $H^\i(V)$ has an
isometric extension to a function in $H^\i(\O)$.
(This is the same as saying
 it has the $N$ point extension property for every $N$.)
We shall say that $V$ has the {\em complete extension property} if whenever $f: V \to \M_r$ is a bounded  holomorphic matrix-valued function, taking values in the $r$-by-$r$ complex matrices $\M_r$, then there is an extension $F: \O \to \M_r$ satisfying  $\| F \|_{H^\infty(\O, \M_r)} = \| f \|_{H^\infty(V, \M_r)}$.

Corollary \ref{cora1} says 
that whenever an algebraic subset of $\D^3$ has the $2$ point extension property, it automatically has the $N$ point extension property for every $N$ (and has it for matrix-valued functions too).

A subset $V$ of $\Omega$ is a \emph{retract} if there is a holomorphic map
$r:\Omega\to V$ such that $r|_V$ is the identity.  Retracts have the
complete extension property, since one can take $F=f\circ r$.  Retracts of
the polydisk were classified by Heath and Suffridge \cite{hs81}; they are
graphs over lower dimensional polydisks.

In \cite{ghw08},  Guo, Hang and Wang proved that in $\D^3$, every algebraic set for which there is a linear isometric extension from $H^\i(V)$ to $H^\i(\D^3)$ must be a retract. 
Theorem \ref{thma1} says that if one drops the linearity assumption, one also gets $\K$ (and its automorphic images).
Extension sets in the polydisk have been studied from several points of
view; see, for example, \cite{si75,agmcvn,ghw08,maci19,kmc20}. 

\subsection{The Carath\'eodory pseudodistance}
\label{subsecbb}

Let
\[
 \rho(\lambda,\mu)=\left|\frac{\lambda-\mu}{1-\bar\lambda\mu}\right|
\]
be the pseudohyperbolic distance on $\D$.  For a complex analytic set $V$,
define
\[
 d_V(\lambda,\mu)=
 \sup\{\rho(f(\lambda),f(\mu)):f\in\hol(V,\D)\}.
\]
If $V\subseteq\Omega$, restriction gives
$d_V(\lambda,\mu)\geq d_\Omega(\lambda,\mu)$ for $\lambda,\mu\in V$.
We call $V$ a \emph{Carath\'eodory set} in $\Omega$ if equality holds for
every pair of points of $V$.  Equivalently, every two-point interpolation
problem on $V$ that can be solved by a disk-valued holomorphic function can also
be solved in $\Omega$.  Thus a Carath\'eodory set is
exactly a set with the two-point extension property.

\subsection{The set $\K$}
\label{subsecbc}

The surface $\K$ first appeared  in work of the first author, where he showed
it is the uniqueness variety for certain extremal three-point
Pick problems \cite{kosthree}.  Kosi\'nski and Zwonek proved that $\K$ is a
Carath\'eodory set in $\D^3$  \cite{kz21}.  In
\cite{kmc26} we proved that, up to automorphisms of the tridisk, it is the
only algebraic Carath\'eodory set in $\D^3$ that is not a retract.

Let $\kappa$ be the rational function
\begin{equation}\label{eqbc1}
 \kappa(x,y)=\frac{xy-x-y}{1-x-y}
\end{equation}
and
\[
 D_\kappa=\{(x,y)\in\D^2:|\kappa(x,y)|<1\}.
\]
Then
\[
 \K=\{(x,y,\kappa(x,y)):(x,y)\in D_\kappa\}.
\]

\subsection{Von Neumann inequalities and spectral sets}
\label{subsecbg}

If $T=(T_1,\ldots,T_d)$ is a commuting tuple of operators and
$X\subseteq\C^d$, we say $X$ is a  spectral set if $\sigma(T) \subseteq \overline{X}$ and
\[
 \|q(T)\|\leq\sup_{z\in X}|q(z)|
\]
for every rational function $q$ with poles off $\overline{X}$.   If $Q=[q_{ij}]$ is an $r\times r$
matrix-valued rational function, we write
\[
 Q(T)=[q_{ij}(T)]\quad\hbox{on }\HH\otimes\C^r,
 \qquad
 \|Q\|_X=\sup_{z\in X}\|Q(z)\|_{\M_r}.
\]
If $\| Q(T)\| \le \| Q \|_X$ for every matrix-valued rational function $Q$ with poles off $\overline{X}$, the spectral set is
called complete.

Von Neumann's inequality \cite{vonN51} says that the disk is a complete
spectral set for every contraction.  Ando's theorem \cite{and63} says that
the bidisk is a complete spectral set for every pair of commuting
contractions.  By a contraction we mean a linear  operator on a Hilbert space of norm at most one; a
strict contraction has norm strictly less than one.

\subsection{The Schur-Agler class}
\label{subsecbc1}

Let us define the {\em Agler norm}  on holomorphic functions on the polydisk by
\[
\| \phi \|_{\A_d} = \sup \{ \| \phi(T) \| : \ T = (T_1, \dots, T_d) {\rm \ are\ commuting\ strict\ contractions} \} .
\]
When $d=1$ or $2$, this is the same as the $H^\i(\D^d)$ norm, but when $d > 2$ it is strictly larger
 \cite{var74}.
The Schur-Agler class is the set of holomorphic  $\phi$ with $\| \phi \|_{\A_d} \le 1$.

We can strengthen Theorem \ref{thma1} to:

\begin{theorem}\label{thmbc1}
For every $r \ge 1$ and every $\phi \in H^\infty(\K, \M_r)$ there is a $\Phi\in H^\infty(\D^3, \M_r)$
such that $\Phi|_\K=\phi$ and $\|\Phi\|_{\A_3}=\|\phi\|_\K$.
\end{theorem}

\subsection{Ando sets}
\label{subsecbc2}

Let $V$ be a semi-algebraic set in $\C^d$, which means $V$ is given by polynomial equations and inequalities.
So there are polynomials $q_j \in \C[x_1, \dots, x_d]$ so that $V$ has the form
\be
\label{eqa1.1}
V = \{ x \in \C^d: P_j(q_j(x)) \ {\rm holds\ for }\ 1 \le j \le N \} ,
\ee
where each $P_j(q(x))$ is one of 
\[
\{ q(x) =0, |q(x)| < 1, |q(x)| \le 1, |q(x)| > 1, |q(x)| \ge 1, \Re q(x) >0, \Re q(x) \ge 0 \}.
\]
Given such a $V$, we shall let $\Op(V)$ denote all $d$-tuples of commuting operators on a Hilbert space that satisfy the same equalities and inequalities, where we replace absolute values by operator norms.
So, for example, $\Op(\D^2)$ is the collection of all commuting pairs of strict contractions, and $\Op(\overline{\D^2})$ is the collection of all commuting pairs of contractions. 
Strictly speaking $\Op(V)$ depends not just on $V$, but the specific choice of inequalities to define $V$.
As a set in $\C$, we have $\D = \{ x : |x| < 1 \} = \{ x : |x^2| < 1 \}$. But for operators,
\[
\{ T : \| T \| < 1 \} \subsetneq \{ T : \| T^2 \| <  1 \} .
\]
However, for simplicity of notation, we shall assume that the inequalities defining $V$ are understood.
\begin{defin}
\label{defa1}
Let $V$ be a semi-algebraic set in $\C^d$. We say $V$ is an Ando set if, for every polynomial $p \in \C[x_1, \dots, x_d]$, we have
\be
\label{eqa1.2}
\| p(T) \| \le \sup_{x \in V} |p(x)|\quad \forall\ T \in \Op(V).
\ee
If the same inequality holds whenever $p$ is a matrix-valued polynomial, we say $V$ is a complete Ando set.
\end{defin}

Theorem~\ref{thma2} can be thought of as a theorem about a pair of operators, because
\eqref{eqa2} determines the third coordinate rationally.  Here is the
two variable formulation; we shall prove this in Section \ref{secf}.
\begin{theorem}\label{thmbg1}
The set $D_\kappa$ is a complete Ando set.
In other words, 
whenever 
 $T_1$ and $T_2$ are commuting operators on a Hilbert space $\H$, such that
$T_1,T_2$ and $\kappa(T_1,T_2)$ are all strict contractions, 
then for every
$\M_r$-valued polynomial $q$  in two variables, we have
\begin{equation}\label{eqbg1}
 \|q(T_1,T_2)\|_{B(\H\otimes\C^r)}
 \leq \sup_{\lambda\in D_\kappa}\|q(\lambda)\|.
\end{equation}

\end{theorem}
%

\subsection{The symmetrized bidisk and tridisk}
\label{subsecbd}

The symmetrized bidisk was introduced by Agler and Young in connection with
spectral interpolation \cite{ay99}.  It is
\[
 \G_2=\{(x+y,xy):x,y\in\D\}.
\]
Its geometry has since been studied extensively; see, for example,
\cite{ay04}.  
In three variables, write $s_1,s_2,s_3$ for the elementary symmetric
polynomials,
\[
 s_1=x+y+z,\qquad s_2=xy+xz+yz,\qquad s_3=xyz,
\]
and let
\[
 \pi(x,y,z)=(s_1(x,y,z),s_2(x,y,z),s_3(x,y,z)).
\]
The symmetrized tridisk is $\G_3=\pi(\D^3)$.  We write $\Gamma_2$ and
$\Gamma_3$ for the closures of $\G_2$ and $\G_3$.

The following root criteria will be used repeatedly.  The bidisk statement
is due to Agler and Young; see \cite{ay99,ay04}.  The recursive description
of the tridisk is due to Costara \cite{cos05}.

\begin{theorem}[Agler--Young; Costara]\label{thmbd1}
\begin{enumerate}
\item A point $(s,p)$ belongs to $\G_2$ if and only if
\[
 |s-\bar s p|<1-|p|^2.
\]
It belongs to $\Gamma_2$ if and only if $|s|\leq2$ and
\[
 |s-\bar s p|\leq1-|p|^2.
\]
In particular, if $|p|=1$, this says $s=\bar s p$ and $|s|\leq2$.

\item Suppose $|s_3|<1$, and define
\begin{equation}\label{eqbd1}
 \beta_1=\frac{s_1-\bar s_2s_3}{1-|s_3|^2},\qquad
 \beta_2=\frac{s_2-\bar s_1s_3}{1-|s_3|^2}.
\end{equation}
Then
\[
 (s_1,s_2,s_3)\in\G_3
 \quad\Longleftrightarrow\quad
 (\beta_1,\beta_2)\in\G_2.
\]
Equivalently,
\begin{equation}\label{eqbd2}
 s_1=\beta_1+\bar\beta_2s_3,\qquad
 s_2=\beta_2+\bar\beta_1s_3,
\end{equation}
for some $(\beta_1,\beta_2)\in\G_2$.
\end{enumerate}
\end{theorem}

The equation defining $\K$ is simply $s_1=s_2$.  Thus the image of $\K$
under symmetrization is a two-dimensional slice of $\G_3$.  We shall use
only its first and third coordinates and write
\[
 \LL=\{(s_1(x),s_3(x)):x\in\K\}.
\]
Section~\ref{secc} gives a more concrete description of $\LL$.

\subsection{Fundamental operators}
\label{subsecbe}

We next recall the operator-theoretic object that replaces the scalar
parameters $\beta_1,\beta_2$ in Theorem~\ref{thmbd1}.  If
$P$ is a contraction, write
\[
 D_{P^*}=(I-PP^*)^{1/2}.
\]
For a commuting triple $(S_1,S_2,P)$ having $\Gamma_3$ as a spectral set,
Bisai and Pal associate operators $F_1,F_2$ on the defect space
$\overline{\operatorname{Ran}D_{P^*}}$ satisfying the \emph{fundamental
equations}
\begin{equation}\label{eqbe1}
 S_1^*-S_2P^*=D_{P^*}F_1D_{P^*},\qquad
 S_2^*-S_1P^*=D_{P^*}F_2D_{P^*}.
\end{equation}
See \cite{bp21a,bp21b}.  These operators are called the fundamental
operators of the adjoint triple.

In the slice that occurs in this paper, $S_1=S_2=S$.  When $\|P\|<1$, the defect operator is
invertible, and there is a unique operator $F$ such that
\begin{equation}\label{eqbe2}
 S^*-SP^*=D_{P^*}FD_{P^*}.
\end{equation}

The following result is due to B. Bisai and S.Pal.
\begin{theorem}[Bisai--Pal \cite{bp21a}]
\label{thmbe0}
Let $(S_1,S_2,P)$ be a $\Gamma_3$-contraction, and let
$F_1,F_2$ be the fundamental operators of the adjoint triple
$(S_1^*,S_2^*,P^*)$, satisfying \eqref{eqbe1}.
Suppose that $F_1$ and $F_2$ commute. Then, for every
$a\in\overline{\D}$,
\[
 (\bar a I-aF_2^*)(aI-\bar a F_2)
 \leq
 \big((1+|a|^2)I-aF_1^*\big)
 \big((1+|a|^2)I-\bar a F_1\big).
\]
Moreover, if $r(F_1)\leq 2$, then
\[
 \left\|
 (aI-\bar aF_2)
 \big((1+|a|^2)I-\bar aF_1\big)^{-1}
 \right\|
 \leq 1,
 \qquad a\in\D .
\]
\end{theorem}

We want a variant of their theorem.

\begin{theorem}[Fundamental operator on the symmetric slice]
\label{thmbe1}
Let $T=(T_1,T_2,T_3)$ be a commuting triple of strict contractions satisfying
\eqref{eqa2}, and put
\[
 S=s_1(T)=s_2(T),\qquad P=s_3(T),\qquad
 D=(I-PP^*)^{1/2}.
\]
Let $F$ be the unique operator  such that
\be
\label{eqbe2.1}
 S^*-SP^*=DFD.
\ee
Then, for every $a\in\T$,
\begin{equation}\label{eqbe3}
 3I-(2\bar a-\bar a^2)F-(2a-a^2)F^*\geq0.
\end{equation}
\end{theorem}

If $(S,S,P)$ were already known to have $\Gamma_3$ as a spectral set, this
would follow immediately from Theorem \ref{thmbe0}. 
We prove Theorem~\ref{thmbe1}
 in Section~\ref{secd}.

\subsection{Boundary symbols and Pal's dilation theorem}
\label{subsecbf}

The fundamental operator gives rise to an analytic pencil.
Given $F$, set
\begin{equation}\label{eqbf1}
 A(z)=F^*+zF,\qquad z\in\D.
\end{equation}
On the unit circle, $A(\zeta)^*=\bar\zeta A(\zeta)$, so after multiplication
by a unimodular scalar the operator is self-adjoint.  Thus the boundary
pencil is normal, and its spectrum can be analyzed by ordinary one-variable
spectral theory.

The following theorem is due to Pal.
\begin{theorem}[Pal \cite{pal23}]
\label{thmpal}
Let $(S_1,\ldots,S_{n-1},P)$ be a pure $\Gamma_n$-contraction
on a Hilbert space $\H$, and let $(B_1,\ldots,B_{n-1})$ be the
fundamental operator tuple of
\[
 (S_1^*,\ldots,S_{n-1}^*,P^*).
\]
Assume that, for every $z\in\overline{\D}$,
\[
 \left(
 \frac{n-1}{n}(B_1^*+B_{n-1}z),
 \frac{n-2}{n}(B_2^*+B_{n-2}z),
 \ldots,
 \frac1n(B_{n-1}^*+B_1z)
 \right)
\]
is a $\Gamma_{n-1}$-contraction.

On
\[
 \mathcal K=H^2(\D)\otimes\mathcal D_{P^*},
 \qquad
 \mathcal D_{P^*}=\overline{\operatorname{Ran}D_{P^*}},
\]
define
\[
 T_i=I\otimes B_i^*+M_z\otimes B_{n-i},
 \qquad 1\leq i\leq n-1,
\]
and
\[
 V=M_z\otimes I.
\]
Then
\[
 (T_1,\ldots,T_{n-1},V)
\]
is a minimal pure $\Gamma_n$-isometric dilation of
$(S_1,\ldots,S_{n-1},P)$.
\end{theorem}

Again, we want a special case of it, but without knowing {\em a priori} that we have a $\Gamma_3$ contraction.
\begin{theorem}[Hardy-space model on the symmetric slice]
\label{thmbf1}
Assume the hypotheses and notation of
Theorem~\ref{thmbe1}, and let
\[
 A(z)=F^*+zF,\qquad B=M_A,\qquad U=M_z
\]
on $H^2(\HH)$.  Define
\begin{equation}\label{eqbf2}
 Wh=\sum_{k\geq0}z^kDP^{*k}h.
\end{equation}
Then $W:\HH\to H^2(\HH)$ is an isometry and
\begin{equation}\label{eqbf3}
 W^*B=SW^*,\qquad W^*U=PW^*.
\end{equation}
Moreover,
\be
\label{eqbf4}
 \overline{\operatorname{span}}\{U^kW\HH:k\geq0\}=H^2(\HH).
\ee
Thus $(S,P)$ is the compression of $(B,U)$ to the coinvariant subspace
$W\HH$.  On $L^2(\T;\HH)$ the corresponding boundary multiplication
operators are multiplication by $(A(\zeta),\zeta)$.
\end{theorem}
We prove Theorem \ref{thmbf1} in Section \ref{secd}.

\section{The set $\LL$ in the symmetrized tridisk}
\label{secc}

We now specialize the scalar geometry of Theorem~\ref{thmbd1} to
the slice $s_1=s_2$.  Since the first two symmetric coordinates agree, a
point of the slice is determined by $(s,p)=(s_1,s_3)$. We have
\[
 \LL=\{(s,p)\in\C^2:
 h(w) = w^3-sw^2+sw-p\text{ has all its roots in }\D\}.
\]

Costara's reduction from $\G_3$ to $\G_2$ converts the condition that a cubic have all its roots in $\D$ to a condition that a quadratic does. 
On $\pi(\K)$, the two reduced coefficients are equal, so we consider the following set  $\Delta$.

\begin{lemma}\label{lemc1}
Let
\[
 \Delta=\{\beta\in\C: h_\beta(w) = w^2-\beta w+\beta
                         \text{ has both roots in }\overline{\D}\}.
\]
Then $\Delta$ is compact, convex, invariant under complex conjugation, and
\begin{equation}\label{eqc1}
 \Delta=\bigcap_{|a|=1}
 \{\beta:2\operatorname{Re}((2\bar a-\bar a^2)\beta)\leq3\}.
\end{equation}
A point of $\Delta$ lies in its interior if and only if the corresponding
quadratic has both roots in $\D$.  In particular, if $\beta\in\Delta$ and
$0\leq t<1$, then $t\beta\in\operatorname{int}\Delta$.
\end{lemma}

\begin{proof}
Compactness, conjugation invariance and $0\in\operatorname{int}\Delta$
follow from the root description.
 If $u,v$ are the roots for $\beta\in\Delta$, then for any $a \in \D$
\be
\label{eqc1.1}
a \frac{u-a}{1- \bar a u} \frac{v-a}{1- \bar a v} =: \frac{R}{Q}
\ee
is in $\D$. Expanding, we have
\[
 R=a\beta-a^2\beta+a^3,\qquad Q=1-\bar a\beta+\bar a^2\beta.
\]
So we have 
\[
0\  \le \  \frac{|Q|^2-|R|^2}{1-|a|^2}
 =1+|a|^2+|a|^4-
 2\operatorname{Re}\bigl(((1+|a|^2)\bar a-\bar a^2)\beta\bigr).
\]
Taking radial limits in $a$ gives the inequalities in \eqref{eqc1}.

Conversely, suppose $\beta\notin\Delta$, and let $t\beta$ be the last point
of the segment from $0$ to $\beta$ that lies in $\Delta$.  Then $0<t<1$,
and the quadratic  $h_{t\beta}$ has a unimodular root $a$.  The root is not $1$,
and $t\beta=a^2/(a-1)$.  Therefore
\[
 \operatorname{Re}((2\bar a-\bar a^2)t\beta)
 =\operatorname{Re}\left(2+\frac1{a-1}\right)=\frac32,
\]
so 
\[
2\operatorname{Re}((2\bar a-\bar a^2)\beta) > 3.
\]
  Thus
\eqref{eqc1} holds, and the same calculation shows
that if $\beta \in \Delta$ and $h_\beta$ has  a unimodular root then $\beta$ is on the boundary of $\Delta$.
Convexity follows since $\Delta$ is an intersection of half-planes.   
 Since $\Delta$
contains a neighborhood of zero, if $\beta \in \Delta$ then $t\beta$ is an  interior point for $0\leq t<1$.
\end{proof}

For a polynomial $h$ of degree at most $m$, its reversal of length $m$ is
\[
 h^\#(w)=w^m\overline{h(1/\bar w)}.
\]
Thus, if $h(w)=\sum_{j=0}^mc_jw^j$, then
$h^\#(w)=\sum_{j=0}^m\bar c_{m-j}w^j$.

\begin{lemma}\label{lemc2}
If $\beta\in\operatorname{int}\Delta$ and $|p|<1$, then
$(\beta+p\bar\beta,p)\in\LL$.
If $\beta\in\Delta$ and $|\zeta|=1$, the point
$(\beta+\zeta\bar\beta,\zeta)$ belongs to $\overline\LL$.
\end{lemma}

\begin{proof}
Set $h(w)=w^2-\beta w+\beta$.  Then
\begin{equation}\label{eqc2}
 wh(w)-p h^\#(w)
 =w^3-(\beta+p\bar\beta)w^2
  +(\beta+p\bar\beta)w-p.
\end{equation}
Since $|h^\#(w)|=|h(w)|$ on $\T$, if $|p| < 1$ 
Rouch\'e's theorem says if both roots of $h$ are in $\D$, then all the roots 
of \eqref{eqc2} are in $\D$.

  For the second assertion apply the first to 
$t\beta$ and $t\zeta$ and let $t \uparrow1$.
\end{proof}

\begin{proposition}\label{propc2}
Every point of $\LL$ can be written
\[
 (s,p)=(\beta+p\bar\beta,p)
\]
with $|p|<1$ and $\beta\in\operatorname{int}\Delta$.  Conversely every
such pair belongs to $\LL$.
\end{proposition}

\begin{proof}
The converse is Lemma~\ref{lemc2}.  For the forward implication,
apply Costara's formula \eqref{eqbd1} to $(s,s,p)\in\G_3$.
The two reduced coefficients $\beta_1$ and $\beta_2$ are equal; call their common value $\beta$.
Then $(\beta,\beta)\in\G_2$, so the quadratic
$w^2-\beta w+\beta$ has its roots in $\D$, i.e.
$\beta\in\operatorname{int}\Delta$.  Formula
\eqref{eqbd2} gives $s=\beta+p\bar\beta$.
\end{proof}

\section{The symmetric case}
\label{secd}

We first prove the two main results for symmetric functions.  Symmetry is
what allows us to replace the three variables $(x,y,z)$ by the two
coordinates $(s,p)=(s_1,s_3)$ on $\LL$.  The section has three steps.  We
first construct the fundamental operator and the Hardy-space model.  We
then obtain an $H^\infty$ estimate in finite dimension.  Finally we turn
that estimate into finite interpolation and then a norm-preserving
extension theorem.

\subsection{The proofs of Theorems \ref{thmbe1} and \ref{thmbf1}}
\label{subsecda}

Let $T=(T_1,T_2,T_3)$ be a commuting triple of strict contractions
satisfying \eqref{eqa2}.  Set
\[
 S=s_1(T)=s_2(T),\qquad P=s_3(T),\qquad
 D=(I-PP^*)^{1/2},\qquad X=S^*-SP^*.
\]
Since $\|P\|<1$, the operator $D$ is invertible.

\begin{proof}[Proof of Theorem~\ref{thmbe1}]
 Put $X=S^*-SP^*$, and define $F = D^{-1} X D^{-1}$.
(Since $P$ is a strict contraction, $D$ is invertible.)

For $a\in\D$ put
\[
 Q_a=\prod_{j=1}^3(I-\bar aT_j^*),\qquad
 R_a=\prod_{j=1}^3(T_j^*-aI).
\]
Each factor of $R_aQ_a^{-1}$ is a disk automorphism applied to a
contraction.  The factors commute, so their product is a contraction.
Hence $Q_a^*Q_a-R_a^*R_a\geq0$.

Write $c=-\bar a+\bar a^2$ and $d=-\bar a^3$.  Since $s_1(T)=s_2(T)=S$,
\[
 Q_a=I+cS^*+dP^*,\qquad
 R_a=\bar d I+\bar cS^*+P^*.
\]
Calculating, we get 
\[
0 \leq  \frac{Q_a^*Q_a-R_a^*R_a}{1-|a|^2}
 =(1+|a|^2+|a|^4)D^2-u_aX-\bar u_aX^*,
\]
where $u_a=(1+|a|^2)\bar a-\bar a^2$.  
Multiplying on both sides by $D^{-1}$ and letting $|a| \uparrow 1$, we get
\begin{equation}\label{eqda2}
 3I-(2\bar a-\bar a^2)F-(2a-a^2)F^*\geq0,
 \qquad a\in\T.
\end{equation}
This is \eqref{eqbe3}. 
\end{proof}
The {\rm numerical range} of an operator $A$ is $\{ \la A v,  v \ra : \| v \| = 1 \}$.
Applying Lemma \ref{lemc1} to \eqref{eqda2}, we get:
\begin{cor}
\label{cord1}
With $F$ as in Theorem \ref{thmbe1}, the numerical range of $F$ is contained in $\Delta$.
\end{cor}

\begin{proof}[Proof of Theorem~\ref{thmbf1}]
With $F$ supplied by Theorem~\ref{thmbe1}, set
$A(z)=F^*+zF$, $B=M_A$, and $U=M_z$.  Define $W$ by
\eqref{eqbf2}.
As
\[
 \sum_{k=0}^n\|DP^{*k}h\|^2
 =\|h\|^2-\|P^{*(n+1)}h\|^2
\]
telescopes, we get $W$ is an isometry
and $W^*(z^ke)=P^kDe$.

From the definition of $F$ and the fact that $S$ commutes with $P$, we get
\[
 (DF^*+PDF)D=(S-PS^*)+P(S^*-SP^*)=SD^2,
\]
so \be
\label{eqda2.5}
DF^*+PDF
= SD.
\ee
As $W^* z^n h = P^n D h$ for $h \in \HH$, we get
\[
W^* B z^n h = P^n(D F^* + P DF) h ,
\]
which by \eqref{eqda2.5} equals $SW^* z^n h$, so 
$W^* B = S W^*$. Similarly, we can check on monomials that $W^* U = PW^*$, so \eqref{eqbf3} holds.

 Finally,
\[
 Wh-UWP^*h=Dh,
\]
so $\overline{\operatorname{span}}\{U^kW\HH:k\geq0\}$
 contains the constant functions with values in
$\operatorname{Ran}D=\HH$, and hence all vector-valued polynomials.  This
proves Theorem~\ref{thmbf1}.
\end{proof}

\subsection{$\K$ is a complete Ando set for symmetric polynomials}
\label{subsecda2}

Recall that $A(z) = F^* + zF$.

\begin{lemma}\label{lemda1}
If $\zeta\in\T$ and $\lambda\in\spec(A(\zeta))$, then
$(\lambda,\zeta)\in\overline\LL$.
\end{lemma}

\begin{proof}
Since $A(\zeta)^*=\bar\zeta A(\zeta)$, the operator $A(\zeta)$ is a
unimodular multiple of a self-adjoint operator and hence is normal.
For normal operators, the convex hull of their spectrum equals the closure of their numerical range
(see, for example, \cite{ber64}), so if
$\lambda\in\spec(A(\zeta))$, then
$\lambda=\bar\beta+\zeta\beta$ for some
$\beta$ in the closure of the numerical range of $F$. 
 Corollary \ref{cord1} gives
$\beta\in\Delta$.  Lemma~\ref{lemc2}, applied to
$\bar\beta$, yields $(\lambda,\zeta)\in\overline\LL$.
\end{proof}

\begin{theorem}\label{thmda1}
Let $r\geq1$.  If $P$ is an $\M_r$-valued symmetric polynomial in three
variables, then
\begin{equation}\label{eqda3}
 \|P(T_1,T_2,T_3)\|\leq\|P\|_\K.
\end{equation}
\end{theorem}

\begin{proof}
Let $Q=[q_{ij}]$ be an $\M_r$-valued polynomial in $(s,p)$.  By
Lemma~\ref{lemda1} and the spectral theorem,
\[
 \|Q(A(\zeta),\zeta)\|\leq\|Q\|_\LL,\qquad \zeta\in\T.
\]
Therefore multiplication by $Q(A(\zeta),\zeta)$ on
$L^2(\T;\HH\otimes\C^r)$ has norm at most $\|Q\|_\LL$, and its restriction
to $H^2(\HH\otimes\C^r)$ is $Q(B,U)$.  Amplifying the intertwining identities in
Theorem~\ref{thmbf1} gives
\[
 \|Q(S,P)\|
 =\|(W\otimes I_r)^*Q(B,U)(W\otimes I_r)\|
 \leq\|Q\|_\LL.
\]
Every symmetric polynomial in $(x,y,z)$ is a polynomial in the elementary
symmetric functions.  On $\K$, $s_1=s_2$, so it becomes a polynomial in
$(s_1,s_3)$.  Applying the preceding estimate to $Q(S,P) = P(T)$ proves
\eqref{eqda3}.
\end{proof}

\subsection{The finite-dimensional holomorphic calculus}
\label{subsecdb}

For the full extension problem we need bounded holomorphic functions, not only
polynomials.  The next lemma says that the
spectrum of the pencil $A(z)$ stays inside $\LL$  when $z \in \D$.
\begin{lemma}\label{propdb1}
Assume $\HH$ is finite dimensional and the triple $T$ is simultaneously
diagonalizable.  Then
\begin{equation}\label{eqdb1}
 (\lambda,z)\in\LL
 \quad\text{whenever }z\in\D,
 \ \lambda\in\spec(A(z)).
\end{equation}
\end{lemma}

\begin{proof}
Choose a unit eigenvector $v$ of $A(z)$ for $\lambda$, and put
$\beta=\langle Fv,v\rangle$.  By Corollary~\ref{cord1},
$\beta\in\Delta$.  Also
$\lambda=\bar\beta+z\beta$.
If $\beta\in\operatorname{int}\Delta$, Lemma~\ref{lemc2} gives
the conclusion.

Suppose instead that $\beta\in\partial\Delta$.  Choose a unimodular root $a$ of
$w^2-\beta w+\beta$, and put $c=2\bar a-\bar a^2$.
The calculation in the proof of
Lemma~\ref{lemc1} gives
\[
 2\operatorname{Re}\big((2\bar a-\bar a^2)\beta\big)=3.
\]
 Hence
\[
 cFv+\bar cF^*v=3v.
\]
But we also have
\[
F^*v+zFv=\lambda v, 
\]
so
$Fv=\beta v$ and $F^*v=\bar\beta v$.  Therefore $\C v$ reduces $F$.

Let $\tau\in\T$ be a root of $h(w)=w^2-\bar\beta w+\bar\beta$.  Then
$h^\#(\tau)=0$ as well, and \eqref{eqc2} shows that
$q_\tau(s,p)=\tau^3+(\tau-\tau^2)s-p$ vanishes at
$(\bar\beta+z\beta,z)$ for every $z$.  Hence $q_\tau(B,U)$ vanishes on
$H^2(\C v)$.  Let $E$ be the orthogonal projection onto this reducing
subspace. As $q_\tau(B,U) E = 0$, by Theorem~\ref{thmbf1},
\[
 0=Eq_\tau(B,U)^*W=EWq_\tau(S,P)^*.
\]
But
$q_\tau(S,P)=\prod_{j=1}^3(\tau I-T_j)$ is invertible because the $T_j$ are
strict contractions.  Thus $EW=0$.  Since $E$ commutes with $U$, \eqref{eqbf4}
 forces $E=0$, a
contradiction.  Therefore $\beta$ cannot lie on $\partial\Delta$, and the
result follows.
\end{proof}

\begin{lemma}
\label{lemdb1}
Assume $\HH$ is finite dimensional and the triple $T$ is simultaneously
diagonalizable,
satisfies \eqref{eqa2}, and is a tuple of strict contractions.  For every
$r\geq1$ and every $g\in H^\infty(\LL,\M_r)$,
\[
 \|g(S,P)\|\leq\|g\|_{H^\infty(\LL,\M_r)}.
\]
\end{lemma}

\begin{proof}
Write $g=[g_{ij}]$ and set
\[
 G(z)=g(A(z),z)=[g_{ij}(A(z),z)] \ \in \ B(\HH \otimes \C^r).
\]
By Lemma~\ref{propdb1},
$G(z)$ is defined by the usual holomorphic
functional calculus in the first variable.  

Put $M=\|g\|_{H^\infty(\LL,\M_r)}$.  Near a boundary point $\zeta_0=e^{it_0}$, apply the analytic
perturbation theorem for self-adjoint families
\cite[Chapter II, \S6]{kato} to
\[
 H(t)=e^{-it/2}A(e^{it}).
\]
Using a local branch of the logarithm, we obtain holomorphic
functions $\lambda_1,\ldots,\lambda_d$ and a holomorphic invertible
matrix $C$ near $\zeta_0$ such that
\[
 A(z)=C(z)\operatorname{diag}(\lambda_1(z),\ldots,\lambda_d(z))C(z)^{-1},
\]
with $C(z)$ unitary for $z$ on the local arc of $\T$.

Then
\[
 G(z)=(C(z)\otimes I_r)
 \operatorname{diag}\bigl(g(\lambda_1(z),z),\ldots,
 g(\lambda_d(z),z)\bigr)(C(z)^{-1}\otimes I_r).
\]
Lemma~\ref{propdb1} bounds each diagonal entry by $M$. 
Since $C$ is unitary on the boundary arc, compactness of $\T$
implies that for every $\varepsilon>0$ there is $r_0<1$ such that
\[
 \|G(z)\|\le (1+\varepsilon)M,\qquad r_0<|z|<1.
\]
Fix $r\in(r_0,1)$.  Applying the scalar maximum principle on
$|z|<r$ to $\langle G(z)\xi,\eta\rangle$, for unit vectors
$\xi,\eta$, gives
\[
 \|G(z)\|\le (1+\varepsilon)M,\qquad |z|\le r.
\]
Thus the same estimate holds throughout $\D$.  Letting
$\varepsilon\downarrow0$ gives
\[
 \sup_{z\in\D}\|G(z)\|\le M.
\]

Thus multiplication by $G$ on $H^2(\HH\otimes\C^r)$ has norm at most $M$.
Let $W_r=W\otimes I_r$.  If $S^*h=\bar sh$ and $P^*h=\bar ph$, then
$Wh=k_pDh$, where $k_p$ is the Szeg\"{o} kernel $1/(1-\bar pz)$.  The intertwining identities in Theorem~\ref{thmbf1} and the multiplier adjoint formula
give, for $\xi\in\C^r$,
\[
 G(p)^*(Dh\otimes\xi)=Dh\otimes g(s,p)^*\xi.
\]
Hence $M_G^*W_r=W_rg(S,P)^*$.  The joint eigenvectors of $S^*$ and $P^*$ span $\HH$, so
$g(S,P)=W_r^*M_GW_r$, proving the estimate.
\end{proof}

We can relax the hypotheses of Lemma~\ref{lemdb1} by dropping ``strict'', provided the joint eigenvalues lie in $\K$ (not its closure).

\begin{proposition}\label{cordb1}
Assume $\HH$ is finite dimensional and the triple $T$ is simultaneously
diagonalizable,
satisfies \eqref{eqa2}, and is a tuple of  contractions. 
Assume that the joint eigenvalues of $T$ all lie in $\K$.
 For every
$r\geq1$ and every $g\in H^\infty(\LL,\M_r)$,
\[
 \|g(S,P)\|\leq\|g\|_{H^\infty(\LL,\M_r)}.
\]
\end{proposition}

\begin{proof}
Choose a joint eigenbasis $(e_k)$ for $T$, and replace the Hilbert norm by
\[
 \left\|\sum h_ke_k\right\|_\varepsilon^2
 =\left\|\sum h_ke_k\right\|^2+\varepsilon\sum|h_k|^2.
\]
Since every coordinate eigenvalue has modulus strictly less than one, each
coordinate operator is a strict contraction for the new norm.  Apply
Lemma~\ref{lemdb1} and let $\varepsilon\downarrow0$.
\end{proof}

\subsection{Finite interpolation and symmetric extension}
\label{subsecdc}

Let $\mathcal A=A(\D^3)$ be the polydisk algebra, with matrix norms
\[
 \|[a_{ij}]\|_{\M_r(\mathcal A)}
 =\sup_{z\in\overline\D^3}\|[a_{ij}(z)]\|_{\M_r}.
\]

\begin{proposition}\label{propdc1}
Let $r\geq1$, let $f\in H^\infty(\K,\M_r)$ be symmetric, and let
$x_1,\dots,x_m\in\K$ be distinct.  Then
\be
\label{eqdc1}
 \inf\{\|a\|_{\M_r(\mathcal A)}:
 a(x_j)=f(x_j),\ 1\leq j\leq m\}
 \leq\|f\|_{H^\infty(\K,\M_r)}.
\ee
\end{proposition}

\begin{proof}
Because $f$ is symmetric, it descends entry by entry to a function
$g\in H^\infty(\LL,\M_r)$, and
\[
 \|g\|_{H^\infty(\LL,\M_r)}=\|f\|_{H^\infty(\K,\M_r)}.
\]
Let
\[
 I=\{a\in\mathcal A:a(x_j)=0\text{ for all }j\}.
\]
Choose $b\in\M_r(\mathcal A)$ with $b(x_j)=f(x_j)$.
The infimum in \eqref{eqdc1} is
$d=\|b+\M_r(I)\|_{\M_r(\mathcal A/I)}$.  Suppose $d>M:=\|f\|$.

Represent $\mathcal A/I$ completely isometrically on a Hilbert space by a
unital representation $\rho$ (this can be done by \cite{brs90}).  Choose a unit vector
$\xi=(\xi_1,\ldots,\xi_r)$ such that
\[
 \|\rho^{(r)}(b+\M_r(I))\xi\|>M.
\]
Let $e_1,\ldots,e_m$ be polynomials  modulo $I$, satisfying
$e_j(x_k)=\delta_{jk}$, and put
\[
 \mathcal H_0=\operatorname{span}\{\rho(e_j+I)\xi_k:
 1\leq j\leq m,\ 1\leq k\leq r\}.
\]
This space is finite dimensional and invariant under $\rho(\mathcal A/I)$.
Set
\[
 T_i=\rho(z_i+I)|_{\mathcal H_0},\qquad1\leq i\leq3.
\]
The idempotents $\rho(e_j+I)$ diagonalize the tuple simultaneously, its
joint eigenvalues are among the $x_j\in\K$, and it satisfies \eqref{eqa2}.
Moreover,
\[
 \rho^{(r)}(b+\M_r(I))|_{\mathcal H_0\otimes\C^r}=g(S,P).
\]
Proposition~\ref{cordb1} therefore gives norm at most $M$,
contradicting the choice of $\xi$.  Hence $d\leq M$.
\end{proof}

\begin{theorem}\label{thmdc1}
For every $r\geq1$, every symmetric
$f\in H^\infty(\K,\M_r)$ has a symmetric extension
$F\in H^\infty(\D^3,\M_r)$ such that
\[
 \|F\|_{H^\infty(\D^3,\M_r)}
 =\|f\|_{H^\infty(\K,\M_r)}.
\]
\end{theorem}

\begin{proof}
Choose a countable dense sequence in $\K$.  Proposition~\ref{propdc1}
gives, for each $m$, a function $a_m\in\M_r(\mathcal A)$ agreeing with $f$
on the first $m$ points and satisfying
$\|a_m\|\leq\|f\|+1/m$.  
By a normal family argument, a subsequence has a limit 
that
 extends $f$ and has
norm at most $\|f\|$.  Averaging over the six coordinate permutations makes
the extension symmetric without increasing its norm. 
\end{proof}

\section{Proof of Theorem \ref{thma1}}
\label{sece}

We now remove the symmetry hypothesis. First, we make a change 
 of coordinates so $\K$ becomes part of a plane.  Translations
in that plane give a two-dimensional group of automorphisms of $\K$.
They allow us to move the six coordinate permutations far apart, after
which a Gaussian factor singles out one of them.

Put $j=e^{i\pi/3}$ and
\begin{eqnarray}
\notag
 m(\lambda)&\ =\ &j\frac{1-\bar j\lambda}{1-j\lambda},
\\
 \chi(\lambda)&=&\frac3{\pi i}\Log m(\lambda)-1.
\label{eqe1}
\end{eqnarray}
We take the branch of $\Log$ with argument in $(0,\pi)$.

\begin{proposition}
\label{prope1}
The map $m$ sends $\D$ biholomorphically onto the upper half-plane, and
$\chi$ sends $\D$ biholomorphically onto the strip
$-1<\operatorname{Re}w<2$.  Moreover,
\begin{equation}\label{eqe2}
 z\in\K\quad\Longleftrightarrow\quad
 \chi(z_1)+\chi(z_2)+\chi(z_3)=0.
\end{equation}
\end{proposition}

\begin{proof}
The mapping properties of $m$ and $\chi$ are immediate from
\eqref{eqe1}.  Since $j^3=-1$,
\[
 \prod_{k=1}^3(1-\bar jz_k)-
 \prod_{k=1}^3(1-jz_k)
 =i\sqrt3\,(s_1(z)-s_2(z)).
\]
Thus $s_1=s_2$ if and only if $m(z_1)m(z_2)m(z_3)=-1$.  The sum of the
arguments of the three upper-half-plane numbers lies in $(0,3\pi)$, so on
$\K$ it must equal $\pi$.  Taking logarithms gives \eqref{eqe2}.
\end{proof}

If $u_1 \in \R$, let $A_{u_1}$ be the automorphism of the disk
$z \mapsto \chi^{-1} (\chi(z) + i u_1)$.
For $u=(u_1,u_2,u_3)\in\R^3$, let $A_u$ be the 
automorphism of the tridisk $A_u = (A_{u_1}, A_{u_2}, A_{u_3})$.

\begin{corollary}\label{core1}
If $u_1+u_2+u_3=0$, then $A_u$ is an automorphism of $\K$.
\end{corollary}

\begin{proof}
This is immediate from \eqref{eqe2}.
\end{proof}

We shall say $u$ in $\R^3$ is {\em zero-sum} if its three coordinates sum to $0$. The next lemma is key; it says that a function in $H^\i(\K)$ can be approximated by the composition of a symmetric function and  $A_u$ for some zero-sum $u$.
\begin{lemma}
\label{leme1}
Let $f\in H^\infty(\K,\M_r)$.  There are symmetric
$g_n\in H^\infty(\K,\M_r)$ and zero-sum $u_n\in\R^3$ such that
\be
\label{eqe3}
 \|g_n\|_{H^\infty(\K,\M_r)}
 \leq(1+5e^{-n/2})\|f\|_{H^\infty(\K,\M_r)},
\ee
and
\[
 g_n\circ A_{u_n}\longrightarrow f
\]
locally uniformly on $\K$ in matrix norm.  If $f$ is the restriction of a
matrix-valued polynomial $p$, the $g_n$ may be chosen as restrictions of
symmetric members of $\M_r(A(\D^3))$.
\end{lemma}

\begin{proof}
Define
\be
\label{eqe4}
 r_n(z)=f(z)\exp\!\left(\frac{\sum_{k=1}^3\chi(z_k)^2-12}{n}\right).
\ee
Let $u_n = (n,0,-n)$ and
\be
\label{eqe5}
 g_n(z)=\sum_{\sigma\in {\frak S}_3}r_n(A_{-u_n}(\sigma z)).
\ee
Let $Y(z)=(\operatorname{Im}\chi(z_k))_{k=1}^3$.  Since
$\sum_k(\operatorname{Re}\chi(z_k))^2\leq12$,
\[
 \|r_n(z)\|\leq\|f(z)\|e^{-\|Y(z)\|^2/n}.
\]
The sum over permutations makes $g_n$ symmetric.

The six points $\sigma^{-1}u_n$ have pairwise distances at least
$\sqrt2\,n$, so at most one point $A_{-u_n}(\sigma z)$  has $\|Y(A_{-u_n}(\sigma z))\| < n/\sqrt{2}$.
This gives inequality \eqref{eqe3}.

Using $\sigma A_u=A_{\sigma u}\sigma$,
\[
 g_n(A_{u_n}z)
 =r_n(z)+\sum_{\sigma\ne\id}
 r_n(A_{\sigma u_n-u_n}\sigma z).
\]
On compact subsets the first term tends to $f$.  The other terms tend
uniformly to zero, because the imaginary strip coordinates remain bounded
on compact sets while $\|\sigma u_n-u_n\|\geq\sqrt2\,n$.

The same proof works on compact subsets of $\D^3$ in the polynomial case, where now
in \eqref{eqe4} we replace $f(z)$ by $p(z)$ and thus define $r_n(z)$ on the whole tridisk.
The Gaussian factor extends continuously to the closed polydisk, since it is   zero at
the exceptional boundary points where a coordinate is a zero or pole of
$m$.  Hence each $g_n$ belongs to $\M_r(A(\D^3))$.
\end{proof}


\begin{proof}[Proof of Theorem \ref{thma1}:]
Fix $r\geq1$ and $f\in H^\infty(\K,\M_r)$.  Choose $g_n$ and $u_n$ as in
Lemma~\ref{leme1}.  By Theorem~\ref{thmdc1}, each $g_n$ has a
symmetric extension $G_n\in H^\infty(\D^3,\M_r)$ with the same norm.
Therefore
\[
 \|G_n\circ A_{u_n}\|_{\D^3}
 \leq(1+5e^{-n/2})\|f\|_\K.
\]
On $\K$, these functions converge locally uniformly to $f$.  Montel's
theorem gives a subsequence converging locally
uniformly on $\D^3$ to a holomorphic function $F$.  Then $F|_\K=f$ and
$\|F\|_{\D^3}\leq\|f\|_\K$.  
\end{proof}

\section{The Ando inequality on \texorpdfstring{$\K$}{K}}
\label{secf}

The translation argument also has an operator version. 

\begin{lemma}
\label{lemf1}
Let $T=(T_1,T_2,T_3)$ be a commuting triple of strict contractions
satisfying \eqref{eqa2}, and let $u\in\R^3$ satisfy $u_1+u_2+u_3=0$.
Then $A_u(T)$ is again a commuting triple of strict contractions satisfying
\eqref{eqa2}.
\end{lemma}

\begin{proof}
For a strict contraction, $(1- jT_k)$ is invertible for each $k$, 
so the  scalar computation used in Proposition~\ref{prope1} carries over to the holomorphic functional calculus and gives
\[
 T_1 + T_2 + T_3 = T_1 T_2 + T_1 T_3 + T_2 T_3 \quad\Longleftrightarrow\quad
 \prod_{k=1}^3m(T_k)=-I.
\]
The scalar identity
\[
 m(A_{u_k}(\lambda))=e^{-\pi u_k/3}m(\lambda)
\]
then shows that the product is unchanged when $u_1+u_2+u_3=0$.  Hence the
translated tuple still satisfies \eqref{eqa2}.

It remains to check strictness.  Choose $r_k$ with
$\|T_k\|<r_k<1$.  By the one-variable von Neumann inequality,
\[
 \|A_{u_k}(T_k)\|
 \leq\max_{|\lambda|\leq r_k}|A_{u_k}(\lambda)|<1.
\]
Thus every translated coordinate is a strict contraction.
\end{proof}

It follows immediately from Theorem~\ref{thmda1} that we can go from polynomials to $A(\D^3)$.

\begin{lemma}
\label{lemf2}
Let $T$ be a commuting triple of strict contractions satisfying
\eqref{eqa2}. For every symmetric matrix-valued $g\in A(\D^3)$, we have
\[
 \|g(T)\|\leq\|g\|_\K.
\]
\end{lemma}



\begin{proof}[ Proof of Theorem \ref{thma2}: ]
Apply the polynomial case of Lemma~\ref{leme1} to $p$, and denote the
resulting symmetric functions by $g_n$.  By
Lemma~\ref{lemf1}, the tuple $A_{u_n}(T)$ is again a
strict tuple satisfying \eqref{eqa2}.  Lemma~\ref{lemf2}
therefore gives
\[
 \|(g_n\circ A_{u_n})(T)\|
 =\|g_n(A_{u_n}(T))\|
 \leq\|g_n\|_\K
 \leq(1+5e^{-n/2})\|p\|_\K.
\]
The equality is the composition rule for the holomorphic functional
calculus.  Since $g_n\circ A_{u_n}\to p$ locally uniformly on $\D^3$, the
functional calculus gives
$(g_n\circ A_{u_n})(T)\to p(T)$ in norm.  Passing to the limit proves the
inequality.
\end{proof}


\begin{remark}
\label{remf1}
{\rm 
Strictness is a necessary requirement in Theorem \ref{thma2}, even in the scalar case. Indeed,
the function $s_1(x,y,z) = x + y + z$ has $\| s_1 \|_\K = 2$.
One way to see this is to 
 put
$s=s_1(x,y,z)$, $p=xyz$, and $(a,b,c)=(|x|,|y|,|z|)$.
Since $s=s_2(x,y,z)$ on $\K$,
\[
 (1-|p|)^2|s|^2
 \leq |s-p\bar s|^2
 =\bigl|xy(1-c^2)+xz(1-b^2)+yz(1-a^2)\bigr|^2.
\]
By the triangle inequality and the identity
\[
 1-a^2b^2c^2
 -\bigl[ab(1-c^2)+ac(1-b^2)+bc(1-a^2)\bigr]
 =(1-ab)(1-ac)(1-bc)>0,
\]
we have $|s-p\bar s|<1-|p|^2$. Hence $|s|<1+|p|<2$.

To see that $2$ is the supremum, let $z =r$ and let $x,y$ be the roots of $w^2 - r w + (2r-r^2)$.
The triple $(x,y,z)$ is in $\K$ for every $0 < r < 1$, and $s_1 = 2r$.

No polynomial extension of $s_2$ could have norm less than $3$ on $\D^3$, since it would have to have value $3$ at $(1,1,1)$. The holomorphic subvariety $\K$ does not ``see'' the point $(1,1,1)$ that the algebraic variety does.
}
\end{remark}

\begin{proof}[Proof of Theorem \ref{thmbg1}:]
Set $T_3=\kappa(T_1,T_2)$. By \eqref{eqbc1}, the commuting
triple $(T_1,T_2,T_3)$ satisfies \eqref{eqa2}, and all three
coordinates are strict contractions by hypothesis. Apply
Theorem~\ref{thma2} to $p(x,y,z)=q(x,y)$. Since the projection
of $\K$ onto its first two coordinates is $D_\kappa$, we obtain
\[
 \|q(T_1,T_2)\|
 \leq \sup_{(x,y,z)\in\K}\|q(x,y)\|
 =\sup_{(x,y)\in D_\kappa}\|q(x,y)\|.
\]
\end{proof}

\begin{proof}[Proof of Theorem \ref{thmbc1}:]
Let $\mathcal B$ be the completion of the polynomials in the
Agler norm, with the corresponding matrix norms. By taking
a direct sum of representations given by evaluation on
commuting strict contractions, we can regard $\mathcal B$
as a concrete operator algebra.

The proof of Proposition~\ref{propdc1} works with $\mathcal B$
in place of $\mathcal A$: the coordinate functions still
have norm one, and Proposition~\ref{cordb1} gives the same
finite interpolation bound.

The Agler-norm bound is preserved by permutations, the
automorphisms $A_u$, and locally uniform limits. Thus the
proofs of Theorems~\ref{thmdc1} and~\ref{thma1} give an
extension $\Phi$ with $\|\Phi\|_{\A_3}\leq\|\phi\|_\K$.
The reverse inequality follows by evaluation at scalar
tuples in $\K$.
\end{proof}
\section{AI disclosure}
\label{secg}

We made extensive use of ChatGPT in developing these proofs.
Initially, we tried to write Mathematica code to show that $s_1$ could not have an isometric extension.
This failed, and then using ChatGPT we found a formula for an isometric extension of $s_1$. 
 This led us to investigate symmetric functions, and 
 ChatGPT had the idea to build on the results of Bisai-Pal and Pal (Theorems \ref{thmbe0} and \ref{thmpal}) to prove Theorem \ref{thmdc1}. It also developed the localization argument in Lemma  \ref{leme1}, which is
the key to going from symmetric to non-symmetric functions.
We also used ChatGPT when editing the manuscript.

All mathematical arguments were independently checked by the authors, who are solely responsible for the contents.

%
%

\end{document}